\documentclass[12pt]{amsart}
\usepackage{amssymb}

\theoremstyle{plain}
\newtheorem{theorem}{Theorem}[section]
\newtheorem{corollary}[theorem]{Corollary}
\newtheorem{lemma}[theorem]{Lemma}
\newtheorem{proposition}[theorem]{Proposition}

\theoremstyle{definition}
\newtheorem*{question}{Question}

\newcommand{\abs}[1]{\lvert#1\rvert}
\newcommand{\norm}[1]{\lVert#1\rVert}
\newcommand{\C}{\mathbb{C}}
\newcommand{\Z}{\mathbb{Z}}
\newcommand{\Q}{\mathbb{Q}}
\newcommand{\T}{\mathbb{T}}
\newcommand{\B}{\mathcal{B}}
\newcommand{\M}{\mathcal{M}}
\newcommand{\HH}{\mathcal{H}}
\newcommand{\K}{\mathcal{K}}
\newcommand{\A}{\mathcal{A}}
\newcommand{\X}{\mathfrak{X}}

\begin{document}
\baselineskip 18pt

\title[Hyperinvariant subspaces for Bishop operators on $L^p[0,1)$]{Hyperinvariant subspaces\\ for Bishop operators on $L^p[0,1)$}

\author[A.~Tcaciuc]{Adi Tcaciuc}
\address{Department of Mathematics and Statistics, MacEwan University,\newline Edmonton, Alberta, T5J 2P2, Canada}
\email{tcaciuca@macewan.ca}


\begin{abstract}
We show that for every irrational number $\alpha$ the Bishop operator
$T_\alpha$, defined by $(T_\alpha h)(t)=t\,h(\{t+\alpha\})$, has a
non-trivial closed hyperinvariant subspace on $L^p[0,1)$ for
$1\leq p<\infty$. More generally, we show that if $\sigma$ is an ergodic
invertible measure preserving transformation of a standard probability
space $(X,\mu)$ without atoms and $\varphi\in L^\infty(X,\mu)$ is such
that $\int_X\log\abs{\varphi}\,d\mu>-\infty$, then the weighted translation
operator $h\mapsto\varphi\cdot(h\circ\sigma)$ has a non-trivial closed
hyperinvariant subspace on $L^p(X,\mu)$ for $1\leq p<\infty$. The
proof is based on the results of Haagerup and Schultz on invariant
subspaces for operators in a $\mathrm{II}_1$ factor.
\end{abstract}

\maketitle

\section{Introduction}\label{intro}

Let $(X,\mu)$ be a probability space and let $\sigma:X\to X$ be an
invertible measure preserving transformation. For
$\varphi\in L^\infty(X,\mu)$, the \emph{weighted translation operator}
$W_{\varphi,\sigma}$ is defined on $L^2(X,\mu)$ by
$$W_{\varphi,\sigma}h=\varphi\cdot(h\circ\sigma).$$
These operators were first studied by Parrott \cite{Pa65}, who analyzed
their spectrum, numerical range and reducing subspaces. Bastian
\cite{Ba76} showed that every weighted translation operator on a
sufficiently regular measure space can be decomposed into a direct
integral of weighted translation operators in which almost all the
transformations are ergodic. We call $W_{\varphi,\sigma}$ an
\emph{ergodic weighted translation operator} if $\sigma$ is ergodic.

The best known ergodic weighted translation operators are the Bishop
operators. For an irrational number $\alpha\in(0,1)$, the \emph{Bishop
operator} $T_\alpha$ is defined on $L^2[0,1)$ by
$$(T_\alpha h)(t)=t\,h(\{t+\alpha\}),$$
where $\{\cdot\}$ denotes the fractional part, that is,
$T_\alpha=W_{\varphi,\sigma}$ with $\varphi(t)=t$ and
$\sigma(t)=\{t+\alpha\}$. These operators were suggested by E.~Bishop in
the fifties as candidates for operators on a Hilbert space without
non-trivial closed invariant subspaces. Davie \cite{Da74} proved that
$T_\alpha$ has a non-trivial hyperinvariant subspace whenever $\alpha$ is
not a Liouville number. MacDonald \cite{Mac90} extended this result to a
large class of weighted translation operators, and Flattot \cite{Fl08}
was the first to obtain it for some Liouville numbers. More recently,
Chamizo, Gallardo-Guti\'errez, Monsalve-L\'opez and Ubis \cite{CGMU20}
proved that $T_\alpha$ has a non-trivial hyperinvariant subspace whenever
$\log q_{j+1}=O\left(q_j/(\log q_j)^3\right)$, where $(q_j)$ are the
denominators of the convergents of $\alpha$. All these results are based
on a functional calculus argument which goes back to Wermer \cite{We52}
and Atzmon \cite{At84}. It was shown in \cite{CGMU20} (see Theorem 4.1
there) that
this method cannot be applied when the condition
$\log q_{j+1}=O\left(q_j/\log q_j\right)$ fails. For the remaining
irrational numbers the existence of invariant subspaces for $T_\alpha$
was an open question. When $\alpha$ is rational, a power of $T_\alpha$
is a non-scalar self-adjoint multiplication operator, and $T_\alpha$ has
non-trivial hyperinvariant subspaces for elementary reasons.

The weighted translation operators, and in particular the Bishop operators,
are also considered on $L^p(X,\mu)$ for $1\leq p<\infty$, where they are
defined by the same formula, and the result of \cite{CGMU20} mentioned above
holds for $T_\alpha$ on $L^p[0,1)$ for $1\leq p<\infty$ (see Theorem 3.7
there).

In this paper we show that the ergodic weighted translation operators
$W_{\varphi,\sigma}$ for which $\int_X\log\abs{\varphi}\,d\mu>-\infty$ have
non-trivial closed hyperinvariant subspaces on $L^p(X,\mu)$ for
$1\leq p<\infty$. More precisely, we prove the following theorem.

\begin{theorem}\label{main}
Let $(X,\mu)$ be a standard probability space without atoms, let
$\sigma:X\to X$ be an invertible measure preserving transformation which
is ergodic, and let $\varphi\in L^\infty(X,\mu)$ be such that
$$\int_X\log\abs{\varphi}\,d\mu>-\infty.$$
Then $W_{\varphi,\sigma}$ has a non-trivial closed hyperinvariant
subspace on $L^p(X,\mu)$, for every $1\leq p<\infty$.
\end{theorem}

Recall that a probability space is called \emph{standard} if it is
isomorphic, modulo sets of measure zero, to a
complete separable metric space with a Borel probability measure (see
Definition 6.8 in \cite{EFHN15}). Equivalently, it is isomorphic in the
same sense to the disjoint union of an interval with a
multiple of the Lebesgue measure and of at most countably many atoms (see
Remark 7.22 in \cite{EFHN15}). In particular $[0,1)$, the circle and the
tori, with their Lebesgue measures, are standard probability spaces. A
standard probability space
without atoms is isomorphic, modulo sets of measure zero, to $[0,1]$
with the Lebesgue measure, hence, up to an isometric isomorphism, Theorem
\ref{main} is a statement about weighted translation operators on
$L^p[0,1]$.

When $X=[0,1)$ with the Lebesgue measure, $\sigma(t)=\{t+\alpha\}$ and
$\varphi(t)=t$, the transformation $\sigma$ is ergodic since $\alpha$ is
irrational, and $\int_0^1\log t\,dt=-1$, hence we obtain the following
corollary.

\begin{corollary}\label{bishop}
For every irrational number $\alpha\in(0,1)$ and every $1\leq p<\infty$,
the Bishop operator $T_\alpha$ has a non-trivial closed hyperinvariant
subspace on $L^p[0,1)$.
\end{corollary}

For $p=2$, Theorem \ref{main} and Corollary \ref{bishop} were obtained
independently by Gallardo-Guti\'errez and Monsalve-L\'opez \cite{GM26}, in a
preprint which was posted while this paper was being finalized. The case
$p\neq2$ is not considered in \cite{GM26}.

MacDonald \cite{Mac90} obtained hyperinvariant subspaces for weighted
translation operators with $\log\abs{\varphi}$ bounded, under a condition
on the rate of convergence of the ergodic averages of
$\log\abs{\varphi}$. Androulakis and Flattot \cite{AF11} obtained them
for some transformations of $[0,1]$, under a condition on the
discrepancy of their orbits.

If $\varphi$ vanishes on a set of positive measure and is not
identically zero, then the closure of the range of $W_{\varphi,\sigma}$
is a non-trivial hyperinvariant subspace (see Section \ref{final}).
Therefore, for ergodic weighted translation operators the existence of
non-trivial hyperinvariant subspaces is reduced by Theorem \ref{main} to
the case when $\varphi\neq0$ almost everywhere and
$\int_X\log\abs{\varphi}\,d\mu=-\infty$. We do not know what happens in
this case.

We give a brief outline of the approach. Assume first that $p=2$, and
denote by $M_\zeta$ the bilateral shift on
$L^2(\T)$. The operator $T=W_{\varphi,\sigma}\otimes M_\zeta$ belongs to
the group measure space von Neumann algebra $\M=L^\infty(X,\mu)\rtimes\Z$
associated with $\sigma$, which is a $\mathrm{II}_1$ factor by a classical
result of Murray and von Neumann \cite{MvN36}. The Brown measure of $T$
with respect to $\M$ was computed by Dykema and Schultz \cite{DS09}, and
the assumption on $\log\abs{\varphi}$ implies that it is not a Dirac
measure. From the theorem of Haagerup and Schultz
\cite{HS09} it follows that $T$ has a non-trivial closed hyperinvariant
subspace affiliated with $\M$, that is, its projection belongs to $\M$.
In the last step we obtain from this
subspace a non-trivial closed hyperinvariant subspace for
$W_{\varphi,\sigma}$. This step uses only the fact that $\M$ is a factor
and the fact that the operators $I\otimes M_g$,
$g\in L^\infty(\T)$, commute with $\M$.

When $p\neq2$ the operator $W_{\varphi,\sigma}\otimes M_\zeta$ acts on
$L^p(X\times\T)$, and the theorem of Haagerup and Schultz is not
available. For $1\leq p<2$ the last step is the same, and it requires a
closed hyperinvariant subspace for this operator which is not of the
form $L^p(X\times E)$ with $E\subseteq\T$. Some of the hyperinvariant
subspaces constructed in \cite{HS09} are defined in terms of the growth
of the powers of an operator, and this definition makes sense on
$L^p(X\times\T)$. We apply it to the inverse of
$W_{\varphi,\sigma}\otimes M_\zeta-\lambda I$, where
$\lambda>\norm{\varphi}_\infty$. The subspaces defined in this way on
$L^p(X\times\T)$ are closed and hyperinvariant for
$W_{\varphi,\sigma}\otimes M_\zeta$, and we show that for a suitable
$\lambda$ and a suitable rate of growth we obtain a subspace which is
not of the form $L^p(X\times E)$. For this we use again the factor
$\M$, and another result from \cite{HS09}, on the convergence of certain
spectral projections of $\abs{(T^*-\lambda I)^n}$. For $p>2$ the theorem
follows by duality, since the adjoint of a weighted translation operator
on $L^p(X,\mu)$ is a weighted translation operator on $L^{p'}(X,\mu)$,
where $p'$ is the conjugate exponent of $p$.

The proof in \cite{GM26} is also based on the theorem of Haagerup and Schultz
for the operator $W_{\varphi,\sigma}\otimes M_\zeta$, and the last step is
different. In \cite{GM26} it uses the decomposition of the projection as a
direct integral, and in this paper it is based on Lemma \ref{vec}, which also
works on $L^p(X,\mu)$.

Zhu, Fang and Shi \cite{ZFS17} studied the operators $uf(v)$,
$f\in L^\infty(\T)$, in the hyperfinite $\mathrm{II}_1$ factor generated
by two unitaries $u,v$ such that $vu=e^{2\pi i\theta}uv$, where $\theta$
is irrational. They computed the Brown measure of these operators, and
they observed that $uf(v)$ has non-trivial hyperinvariant subspaces
affiliated with the factor when $\int_\T\log\abs{f}\,dm>-\infty$ (see
Theorem 5.3 and Corollary 5.5 in \cite{ZFS17}). When $\sigma$ is the
rotation $t\mapsto\{t+\alpha\}$ of $[0,1)$ by an irrational number
$\alpha$, the factor $\M$ is generated by two such unitaries, with
$\theta=\alpha$, and $T$ is of the form $uf(v)$. Therefore, in this case,
the first part of the argument for $p=2$ can also be obtained from the
results in \cite{ZFS17}.

The paper is organized as follows. In Section \ref{prelim} we fix the
notations, we recall the results that
we need about the Brown measure and about the group measure space
construction, and we show that the Brown measure of $T$ is not a Dirac
measure. In Section \ref{wto} we prove Theorem \ref{main} for $p=2$, and
in Section \ref{general} we prove it in the general case. In Section
\ref{bishopsec} we apply Theorem \ref{main} to Bishop-type operators and
to some related examples, and in Section \ref{final} we discuss the
cases which are not covered by Theorem \ref{main}.

\section{Definitions and Preliminaries}\label{prelim}

For a Banach space $\X$, we denote by $\B(\X)$ the algebra of all
bounded linear operators on $\X$. For $S\in\B(\X)$ we denote by
$\{S\}':=\{A\in\B(\X):AS=SA\}$ the commutant of $S$. A closed subspace
$Y\subseteq\X$ is
called \emph{invariant} for $S$ if $SY\subseteq Y$, and it is called
\emph{hyperinvariant} for $S$ if $AY\subseteq Y$ for every
$A\in\{S\}'$. It is called \emph{non-trivial} if $Y\neq\{0\}$ and
$Y\neq\X$.

Throughout the paper $(X,\mu)$ is a standard probability space without
atoms, $\HH:=L^2(X,\mu)$, and $\sigma:X\to X$ is an invertible measure
preserving transformation which is ergodic, that is, if $A\subseteq X$
is measurable and $\mu(\sigma^{-1}A\,\triangle\,A)=0$, then
$\mu(A)\in\{0,1\}$. Note that $L^p(X,\mu)$ is separable for
$1\leq p<\infty$. For
$a\in L^\infty(X,\mu)$ we denote by $M_a$ the multiplication operator
$h\mapsto ah$ on $\HH$, and we denote by $C_\sigma$ the unitary operator
on $\HH$ defined by $C_\sigma h=h\circ\sigma$. It is easy to see that
\begin{equation}\label{cov}
C_\sigma M_a=M_{a\circ\sigma}C_\sigma\mbox{ for all }a\in L^\infty(X,\mu).
\end{equation}
We fix $\varphi\in L^\infty(X,\mu)$ and we put
$W:=W_{\varphi,\sigma}=M_\varphi C_\sigma$.

We next recall the definition of the Brown measure. Let $\M$ be a von
Neumann algebra with a faithful normal tracial state $\tau$. For
$T\in\M$ denote by $\mu_{\abs{T}}$ the spectral distribution of
$\abs{T}=(T^*T)^{1/2}$ with respect to $\tau$, that is, the unique
probability measure on $[0,\infty)$ such that
$\tau(f(\abs{T}))=\int f\,d\mu_{\abs{T}}$ for every bounded Borel
function $f$. The \emph{Fuglede-Kadison determinant} \cite{FK52} of $T$
is
$$\Delta(T):=\exp\left(\int_0^\infty\log t\,d\mu_{\abs{T}}(t)\right)\in[0,\infty).$$
Brown \cite{Br86} showed that there exists a unique compactly supported
probability measure $\mu_T$ on $\C$, called the \emph{Brown measure} of
$T$, such that
\begin{equation}\label{brown}
\log\Delta(T-\lambda I)=\int_\C\log\abs{z-\lambda}\,d\mu_T(z)\mbox{ for all }\lambda\in\C,\mbox{ and }\tau(T)=\int_\C z\,d\mu_T(z).
\end{equation}
An important ingredient in our proof is the following theorem of
Haagerup and Schultz.

\begin{theorem}\cite[Corollary 7.2]{HS09}\label{hs}
Let $\M$ be a $\mathrm{II}_1$ factor acting on a Hilbert space $\K$ and
let $T\in\M$ be such that the Brown measure $\mu_T$ is not a Dirac
measure. Then there exists a projection $P\in\M$ such that $P\neq0$,
$P\neq I$, and the range of $P$ is invariant under every operator in
$\B(\K)$ which commutes with $T$.
\end{theorem}

When $p\neq2$ we also use the following result of Haagerup and Schultz
(see Lemma 7.18, Theorem 8.1 and its proof in \cite{HS09}).

\begin{theorem}\cite{HS09}\label{hs2}
Let $\M$ be a $\mathrm{II}_1$ factor with tracial state $\tau$, acting on
a Hilbert space $\K$, let $S\in\M$, and let $r>0$ be such that
$\mu_S(\{z\in\C:\abs{z}=r\})=0$. For $n\geq1$ denote by $P_n$ the
spectral projection of $\abs{S^n}$ corresponding to the interval
$[0,r^n]$. Then the sequence $(P_n)$ converges in the strong operator
topology to a projection $P\in\M$ such that
$\tau(P)=\mu_S(\{z\in\C:\abs{z}\leq r\})$.
\end{theorem}

We denote by $\T$ the unit circle, by $m$ the normalized Lebesgue
measure on $\T$, and by $\zeta$ the function $\zeta(z)=z$ on $\T$. For
$g\in L^\infty(\T)$ we denote by $M_g$ the multiplication operator
$h\mapsto gh$ on $L^2(\T)$. Recall that $(\zeta^n)_{n\in\Z}$ is an orthonormal
basis of $L^2(\T)$ and that $M_\zeta$ is the bilateral shift with
respect to this basis. We put
$$\K:=\HH\otimes L^2(\T).$$

We next recall the group measure space construction of Murray and von
Neumann \cite{MvN36} for the transformation $\sigma$. For
$a\in L^\infty(X,\mu)$ put $\pi(a):=M_a\otimes I\in\B(\K)$, and put
$U:=C_\sigma\otimes M_\zeta$. Then $U$ is a unitary operator on $\K$ and
from (\ref{cov}) it follows that
\begin{equation}\label{cov2}
U\pi(a)U^*=\pi(a\circ\sigma)\mbox{ for all }a\in L^\infty(X,\mu).
\end{equation}
We denote by $\M$ the von Neumann algebra generated by $U$ and by all
the operators $\pi(a)$, $a\in L^\infty(X,\mu)$. The following facts are
well known, and we include the short verification for the convenience
of the reader.

\begin{proposition}\label{fact}
With the notations above, the following hold.
\begin{enumerate}
\item\label{f1} The von Neumann algebra $\M$ is a $\mathrm{II}_1$
factor, and its tracial state is
$\tau(a)=\langle a(1\otimes1),1\otimes1\rangle$ for $a\in\M$.
\item\label{f2} For every $g\in L^\infty(\T)$, the operator $I\otimes M_g$
belongs to the commutant $\M'$.
\end{enumerate}
\end{proposition}

\begin{proof}
(\ref{f1}) We identify $L^2(\T)$ with $\ell^2(\Z)$ via the orthonormal
basis $(\zeta^n)_{n\in\Z}$. Then $M_\zeta$ is the bilateral shift,
$1\otimes1$ corresponds to $1\otimes\delta_0$, and $\M$ is the group
measure space von Neumann algebra $L^\infty(X,\mu)\rtimes\Z$ associated
with the action of $\Z$ on $(X,\mu)$ defined by $n\cdot x=\sigma^{-n}(x)$,
with its canonical tracial state $\tau$ (see Definition 3.28,
Section 5.3 and Proposition 5.11 in \cite{Io23}). This action is
ergodic, since $\sigma$ is ergodic. It is also
free, that is, for every $n\neq0$ the set $F_n$ of the fixed points of
$\sigma^n$ has measure zero. Indeed, $F_n$ is invariant under $\sigma$,
hence $\mu(F_n)\in\{0,1\}$. If $\mu(F_n)=1$, then, since $\mu$ has no
atoms, we can pick a measurable set $A\subseteq X$ such that
$0<\mu(A)<1/\abs{n}$. It is easy to see that
$B:=\bigcup_{j=0}^{\abs{n}-1}\sigma^{-j}A$ satisfies
$\mu(\sigma^{-1}B\,\triangle\,B)=0$ and $0<\mu(B)<1$, which contradicts
the ergodicity of $\sigma$. Since the action is free and ergodic, $\mu$
has no atoms and $\mu$ is invariant under the action, it follows that
$\M$ is a $\mathrm{II}_1$ factor (see Theorem 3.30 in \cite{Io23} and
Theorem 7.12 in Chapter V of \cite{Ta79}).

(\ref{f2}) Clearly $I\otimes M_g$ commutes with $U$, with $U^*$, and with
$\pi(a)$ for all $a\in L^\infty(X,\mu)$, hence $I\otimes M_g\in\M'$.
\end{proof}

Throughout the rest of the paper we put
$$T:=W\otimes M_\zeta=\pi(\varphi)U\in\M.$$
The Brown measure of $T$ is known. From Theorem 5.4 in \cite{DS09} it
follows that $\mu_T$ is the normalized arc length measure on the circle
centered at $0$ of radius
$\Delta(T)=\exp\left(\int_X\log\abs{\varphi}\,d\mu\right)$ when
$\int_X\log\abs{\varphi}\,d\mu>-\infty$ (see also Theorem 6 in
\cite{De11}). When $\int_X\log\abs{\varphi}\,d\mu=-\infty$, $\mu_T$ is the
Dirac measure at $0$. For irrational rotations this was also obtained by
Zhu, Fang and Shi (see Theorem 5.3 in \cite{ZFS17}).

In the proof of Theorem \ref{main} for $p=2$ we only need the fact that
$\mu_T$ is not a Dirac measure when
$\int_X\log\abs{\varphi}\,d\mu>-\infty$. We include a proof of this fact,
since it is short and it only requires the computation of $\tau(T)$ and
$\Delta(T)$.

\begin{lemma}\label{notdirac}
Assume that $\int_X\log\abs{\varphi}\,d\mu>-\infty$. Then the Brown
measure $\mu_T$ of $T$, with respect to $(\M,\tau)$, is not a Dirac
measure.
\end{lemma}

\begin{proof}
From (\ref{cov2}) we have that
$T^*T=U^*\pi(\abs{\varphi}^2)U=\pi(\abs{\varphi}^2\circ\sigma^{-1})$,
hence $\abs{T}=\pi(\abs{\varphi}\circ\sigma^{-1})$. Note that
$\tau(\pi(a))=\int_Xa\,d\mu$ for all $a\in L^\infty(X,\mu)$. Since
$\sigma$ is measure preserving, it follows that $\mu_{\abs{T}}$ is the
distribution of $\abs{\varphi}$ with respect to $\mu$, and
$$\log\Delta(T)=\int_X\log\abs{\varphi}\,d\mu>-\infty.$$
We also have that
$\tau(T)=\langle\varphi\otimes\zeta,1\otimes1\rangle=0$. If $\mu_T$ were
the Dirac measure at some $\lambda_0\in\C$, then from (\ref{brown}) we
would have $\lambda_0=\tau(T)=0$, and then $\log\Delta(T)=-\infty$, which
is a contradiction.
\end{proof}

\section{Proof of Theorem \ref{main} for $p=2$}\label{wto}

For $1\leq p<\infty$ we denote by $p'$ the conjugate exponent of $p$ and
by $W_p$ the operator $h\mapsto\varphi\cdot(h\circ\sigma)$ on
$L^p(X,\mu)$, hence $W_2=W$. For $f\in L^p(X,\mu)$ and
$g\in L^{p'}(X,\mu)$ we put $\langle f,g\rangle:=\int_Xf\overline{g}\,d\mu$.
For $1\leq p\leq\infty$ we put
$$\K_p:=L^p(X\times\T,\mu\times m),$$
and for $\xi\in\K_p$ and $z\in\T$ we put $\xi(z):=\xi(\cdot,z)$. Then
$\xi(z)\in L^p(X,\mu)$ for almost all $z\in\T$, and for $\xi\in\K_p$ and
$\eta\in\K_{p'}$ we put
$$\langle\xi,\eta\rangle:=\int_\T\langle\xi(z),\eta(z)\rangle\,dm(z).$$
We identify $\K=\HH\otimes L^2(\T)$ with $\K_2$ by identifying
$h\otimes g$ with the function $(x,z)\mapsto h(x)g(z)$. For
$1\leq p<\infty$, $A\in\B(L^p(X,\mu))$ and $g\in L^\infty(\T)$ we denote
by $A\otimes M_g$ the bounded operator on $\K_p$ defined by
\begin{equation}\label{fib}
\bigl((A\otimes M_g)\xi\bigr)(z)=g(z)A\xi(z)\mbox{ for almost all }z\in\T.
\end{equation}
For a measurable set $E\subseteq\T$ we denote by $L^p(X\times E)$ the
closed subspace of $\K_p$ of all the functions which vanish almost
everywhere outside $X\times E$. Clearly $L^2(X\times E)$ is the range of
the projection $I\otimes M_{\chi_E}$.

We begin by proving the following lemma about closed subspaces of
$\K_p$. We state it for $1\leq p<\infty$, since we also use it in
Section \ref{general}. Note that for every measurable set $E\subseteq\T$
the subspace $L^p(X\times E)$ is invariant under $A\otimes M_g$ for every
$A\in\B(L^p(X,\mu))$ and every $g\in L^\infty(\T)$, hence in the
following lemma the assumption $Y\neq L^p(X\times E)$ cannot be removed.

\begin{lemma}\label{vec}
Let $1\leq p<\infty$, let $\A\subseteq\B(L^p(X,\mu))$ be a unital
subalgebra and let $Y\subseteq\K_p$ be a closed subspace such that
$$(A\otimes M_g)Y\subseteq Y\mbox{ for all }A\in\A\mbox{ and all }g\in L^\infty(\T).$$
If $Y\neq L^p(X\times E)$ for every measurable set $E\subseteq\T$, then
there exist non-zero $x\in L^p(X,\mu)$ and $y\in L^{p'}(X,\mu)$ such that
$\langle Ax,y\rangle=0$ for all $A\in\A$. In particular,
$\overline{\{Ax:A\in\A\}}$ is a non-trivial closed subspace of
$L^p(X,\mu)$ which is invariant under every operator in $\A$.
\end{lemma}

\begin{proof}
Since $\K_p$ is separable, we can pick a sequence $(\xi_j)$ which is
dense in $Y$. We fix a representative of each $\xi_j$ and we put
$$E:=\bigcup_{j\geq1}\{z\in\T:\xi_j(z)\neq0\}.$$
Then $E$ is measurable and $\xi_j\in L^p(X\times E)$ for all $j$, hence
$Y\subseteq L^p(X\times E)$. Since $Y\neq L^p(X\times E)$, from the
Hahn-Banach theorem it follows that there exists a non-zero
$\eta\in\K_{p'}$ which vanishes outside $X\times E$ and such that
$\langle\xi,\eta\rangle=0$ for all $\xi\in Y$. The set
$\{z\in\T:\eta(z)\neq0\}$ has positive measure and it is contained in
$E$, hence there exists $j$ such that the set
$$F:=\{z\in\T:\xi_j(z)\neq0\mbox{ and }\eta(z)\neq0\}$$
has positive measure. Put $\xi:=\xi_j$.

Fix $A\in\A$. For every $g\in L^\infty(\T)$ we have that
$(A\otimes M_g)\xi\in Y$, and from (\ref{fib}) it follows that
$$0=\langle(A\otimes M_g)\xi,\eta\rangle=\int_\T g(z)\langle A\xi(z),\eta(z)\rangle\,dm(z).$$
Since $g\in L^\infty(\T)$ is arbitrary, it follows that
\begin{equation}\label{pointwise}
\langle A\xi(z),\eta(z)\rangle=0\mbox{ for almost all }z\in\T.
\end{equation}
Since $L^p(X,\mu)$ is separable, there exists a sequence $(A_k)$ in the
unit ball of $\A$ which is dense in the unit ball of $\A$ in the strong
operator topology. From (\ref{pointwise}) it follows that there exists a
set $N\subseteq\T$ of measure zero such that
$$\langle A_k\xi(z),\eta(z)\rangle=0\mbox{ for all }k\mbox{ and all }z\in\T\setminus N.$$
Pick $z_0\in F\setminus N$, and put $x:=\xi(z_0)$ and $y:=\eta(z_0)$.
Then $x\neq0$, $y\neq0$, and by density and scaling we have that
$\langle Ax,y\rangle=0$ for all $A\in\A$.

Clearly $\overline{\{Ax:A\in\A\}}$ is a non-trivial closed subspace of
$L^p(X,\mu)$ which is invariant under every operator in $\A$, and this
finishes the proof.
\end{proof}

We next prove the following proposition, which relates the invariant
subspaces of $T$ affiliated with $\M$ to the invariant subspaces of
$W$.

\begin{proposition}\label{proj}
Let $P\in\M$ be a projection such that $P\neq0$, $P\neq I$ and
$TP=PTP$. Then $W$ has a non-trivial closed invariant subspace. If
moreover the range of $P$ is hyperinvariant for $T$, then $W$ has a
non-trivial closed hyperinvariant subspace.
\end{proposition}

\begin{proof}
Denote by $Y$ the range of $P$. From Proposition \ref{fact} (\ref{f2})
we have that $P$ commutes with $I\otimes M_g$ for every
$g\in L^\infty(\T)$, hence
\begin{equation}\label{mg}
(I\otimes M_g)Y\subseteq Y\mbox{ for all }g\in L^\infty(\T).
\end{equation}
Assume towards a contradiction that $Y=L^2(X\times E)$ for some
measurable set $E\subseteq\T$. Then $P=I\otimes M_{\chi_E}$, and from
Proposition \ref{fact} (\ref{f2}) it follows that $P\in\M\cap\M'$. From
Proposition \ref{fact} (\ref{f1}) we have that $\M$ is a factor, hence
$P=0$ or $P=I$, which is a contradiction. Therefore
$Y\neq L^2(X\times E)$ for every measurable set $E\subseteq\T$.

Denote by $\A$ the algebra of all the polynomials in $W$. Since $TP=PTP$
we have that $TY\subseteq Y$. Note that
$W\otimes I=(I\otimes M_{\overline{\zeta}})T$, hence from (\ref{mg}) it
follows that $(W\otimes I)Y\subseteq Y$, and then that
$(A\otimes I)Y\subseteq Y$ for all $A\in\A$. Using (\ref{mg}) again we
obtain that $(A\otimes M_g)Y\subseteq Y$ for all $A\in\A$ and all
$g\in L^\infty(\T)$. From Lemma \ref{vec} it follows that there exists a
non-trivial closed subspace of $\HH$ which is invariant under every
operator in $\A$, and in particular it is invariant for $W$.

Assume now that $Y$ is hyperinvariant for $T$. For every $A\in\{W\}'$
the operator $A\otimes I$ commutes with $T=W\otimes M_\zeta$, hence
$(A\otimes I)Y\subseteq Y$, and from (\ref{mg}) it follows that
$(A\otimes M_g)Y\subseteq Y$ for all $A\in\{W\}'$ and all
$g\in L^\infty(\T)$. Since $\{W\}'$ is a unital subalgebra of $\B(\HH)$,
from Lemma \ref{vec} it follows that there exists a non-trivial closed
subspace of $\HH$ which is invariant under every operator in $\{W\}'$,
that is, a non-trivial closed hyperinvariant subspace for $W$, and this
finishes the proof.
\end{proof}

We are now ready to prove Theorem \ref{main} for $p=2$.

\begin{proof}[Proof of Theorem \ref{main} for $p=2$]
From Proposition \ref{fact} we have that $\M$ is a $\mathrm{II}_1$ factor
acting on $\K$ and $T=W\otimes M_\zeta\in\M$, and from Lemma
\ref{notdirac} it follows that $\mu_T$ is not a Dirac measure. From
Theorem \ref{hs} it follows that there exists a projection $P\in\M$ such
that $P\neq0$, $P\neq I$, and the range of $P$ is hyperinvariant for
$T$. In particular $TP=PTP$, and from Proposition \ref{proj} it follows
that $W=W_{\varphi,\sigma}$ has a non-trivial closed hyperinvariant
subspace, and this concludes the proof.
\end{proof}

\section{Proof of Theorem \ref{main} in the general case}\label{general}

The proof in this section also works for $p=2$. We included the proof
for $p=2$ in Section \ref{wto} since it is shorter and it uses only
Theorem \ref{hs} and Lemma \ref{notdirac}, and since Proposition
\ref{proj} holds without any assumption on $\log\abs{\varphi}$.

Throughout this section we assume that
$\int_X\log\abs{\varphi}\,d\mu>-\infty$ and we fix $1\leq p<\infty$. We
put $T_p:=W_p\otimes M_\zeta$, that is,
$$(T_p\xi)(x,z)=z\,\varphi(x)\,\xi(\sigma x,z)\mbox{ for all }\xi\in\K_p.$$
Note that $T_2=T$. The operator $T^*$ maps $L^\infty(X\times\T)$ into
itself, since
$(T^*v)(x,z)=\overline{z\,\varphi(\sigma^{-1}x)}\,v(\sigma^{-1}x,z)$ for
$v\in\K$, and
\begin{equation}\label{dual}
\langle T_pu,v\rangle=\langle u,T^*v\rangle\mbox{ for all }u\in\K_p\mbox{ and all }v\in L^\infty(X\times\T).
\end{equation}
Recall that $\tau(a)=\langle a(1\otimes1),1\otimes1\rangle$ for all
$a\in\M$, and that $\mu_T$ is the normalized arc length measure on the
circle centered at $0$ of radius $\rho:=\Delta(T)$.

For a bounded operator $V$ on a Banach space $\X$ and for $r>0$ we
denote by $E(V,r)$ the set of all $\xi\in\X$ for which there exists a
sequence $(\xi_n)$ in $\X$ such that
$$\xi_n\to\xi\mbox{ and }\limsup_{n}\norm{V^n\xi_n}^{1/n}\leq r.$$
These subspaces were introduced by Haagerup and Schultz for operators in
a $\mathrm{II}_1$ factor (see Definition 3.1 in \cite{HS09}). Clearly
$E(V,r)$ is a linear subspace of $\X$ which is invariant under every
operator that commutes with $V$, and a diagonal argument shows that
$E(V,r)$ is closed (see the proof of Lemma 3.2 in \cite{HS09}).

We first describe the idea of the proof. Assume that $1\leq p\leq2$ and
let $\lambda>\norm{\varphi}_\infty$, so that $\lambda>\rho$. We pick
$r_0$ such that $\lambda-\rho<r_0<\lambda$. From Theorem \ref{hs2},
applied to $(T-\lambda I)^*$ with $r=r_0$ and with $r=\lambda$, we obtain
projections $P\neq0$ and $Q\neq I$ in $\M$ such that, roughly speaking,
the powers of $(T-\lambda I)^*$ grow at most as fast as $r_0^n$ on the
range of $P$, and the powers of $(T-\lambda I)^{-1}$ decay at least as
fast as
$\lambda^{-n}$ on the range of $I-Q$. Since $\K\subseteq\K_p$, the range
of $I-Q$ is contained in $E((T_p-\lambda I)^{-1},\lambda^{-1})$, and
since $r_0<\lambda$, from the range of $P$ we obtain a non-zero bounded
function which annihilates it, by averaging over the rotations
$z\mapsto wz$ of $\T$ with $w$ close to $1$, which change the growth of
the powers of $(T-\lambda I)^*$ only slightly. Since $\M$ is a factor, it
follows that this subspace is not of the
form $L^p(X\times E)$. For $p>2$ we obtain Theorem \ref{main} by duality
from the case $p<2$.

For $w\in\T$ denote by $R_w$ the unitary operator on $\K$ defined by
$(R_w\xi)(x,z)=\xi(x,wz)$. Clearly $R_w(1\otimes1)=1\otimes1$ and
\begin{equation}\label{rot}
T^*R_w=wR_wT^*\mbox{ for all }w\in\T.
\end{equation}
For $k\in L^2(\T)$ we denote by $J_k$ the bounded operator on $\K$
defined by
$$J_k\xi:=\int_\T k(w)R_w\xi\,dm(w),\mbox{ that is, }(J_k\xi)(x,z)=\int_\T k(w)\xi(x,wz)\,dm(w).$$
The range of $P$ is contained in $\K=\K_2$, while the bounded linear
functionals on $\K_p$ are given by functions in $\K_{p'}$, and for $p<2$
we have $\K_{p'}\subsetneq\K$. In the following lemma, which is the main
tool in this section, we show that for $a\in\M$ the averages of the
function $a(1\otimes1)$ over the rotations of $\T$ are bounded
functions, hence they belong to $\K_{p'}$ for every $p$.

\begin{lemma}\label{bdd}
Let $a\in\M$ and $k\in L^2(\T)$. Then
$J_k(a(1\otimes1))\in L^\infty(X\times\T)$ and
$$\norm{J_k(a(1\otimes1))}_\infty\leq\norm{k}_2\norm{a}.$$
\end{lemma}

\begin{proof}
Put $\xi:=a(1\otimes1)$. For a measurable set $F\subseteq X$, since $\tau$ is
a trace we have that
$$\int_{F\times\T}\abs{\xi}^2\,d(\mu\times m)=\norm{\pi(\chi_F)\xi}^2=\tau(a^*\pi(\chi_F)a)=\tau(\pi(\chi_F)aa^*\pi(\chi_F))\leq\norm{a}^2\mu(F).$$
Since $F$ is arbitrary, it follows that
$\int_\T\abs{\xi(x,z)}^2\,dm(z)\leq\norm{a}^2$ for almost all $x\in X$,
and the claim follows from the Cauchy-Schwarz inequality.
\end{proof}

\begin{proof}[Proof of Theorem \ref{main}]
Assume first that $1\leq p\leq2$. Then $\K\subseteq\K_p$,
$\norm{\xi}_p\leq\norm{\xi}_2$ and $T_p\xi=T\xi$ for all $\xi\in\K$. Put
$L:=\norm{\varphi}_\infty$, $\lambda:=2L$, $S:=T-\lambda I\in\M$ and
$S_p:=T_p-\lambda I\in\B(\K_p)$, and note that $0<\rho\leq L$. Since
$\norm{T_p}\leq L$, the operator $S_p$ is invertible and
$S_p^{-1}=-\sum_{j=0}^\infty\lambda^{-j-1}T_p^j$. In particular,
$\norm{S^{-1}}\leq1/L$ and $S_p^{-1}\xi=S^{-1}\xi$ for all $\xi\in\K$.

We fix $r_0$ such that $\lambda-\rho<r_0<\lambda$, and we fix $\delta>0$
such that $r_0(1+\delta)<\lambda$. For $n\geq1$ denote by $P_n$ and
$Q_n$ the spectral projections of $\abs{(S^*)^n}$ corresponding to the
intervals $[0,r_0^n]$ and $[0,\lambda^n]$, respectively. The Brown
measure of $S$ is the image of $\mu_T$ under the translation
$z\mapsto z-\lambda$. Since $\Delta(A^*)=\Delta(A)$ for all $A\in\M$,
the Brown measure of $S^*$ is the image of $\mu_S$ under complex
conjugation, and since $\lambda$ is real it follows that $\mu_{S^*}$ is
the normalized arc length measure on the circle centered at $-\lambda$
of radius $\rho$. Since $\abs{\rho-\lambda}<r_0$ and
$\abs{-\rho-\lambda}>\lambda$, it is easy to see that
$\mu_{S^*}(\{\abs{z}\leq r_0\})>0$ and
$\mu_{S^*}(\{\abs{z}\leq\lambda\})<1$, and clearly
$\mu_{S^*}(\{\abs{z}=r\})=0$ for all $r>0$. From Theorem \ref{hs2},
applied to $S^*$ with $r=r_0$ and with $r=\lambda$, it follows that
$P_n\to P$ and $Q_n\to Q$ in the strong operator topology, where
$P,Q\in\M$ are projections such that $P\neq0$ and $Q\neq I$. Since
$\abs{S^{-n}}^2=(S^n(S^*)^n)^{-1}=\abs{(S^*)^n}^{-2}$, from the
definition of $P_n$ and $Q_n$ it follows that
\begin{equation}\label{cut}
\norm{(S^*)^nP_n}\leq r_0^n\mbox{ and }\norm{S^{-n}(I-Q_n)}\leq\lambda^{-n}\mbox{ for all }n\geq1.
\end{equation}

Put $Y:=E(S_p^{-1},\lambda^{-1})$. For $\xi\in\K$ put
$\xi_n:=(I-Q_n)\xi$. Then $\xi_n\to(I-Q)\xi$ in $\K$, hence in $\K_p$,
and from (\ref{cut}) we have that
$$\norm{S_p^{-n}\xi_n}_p\leq\norm{S^{-n}(I-Q_n)\xi}_2\leq\lambda^{-n}\norm{\xi}_2\mbox{ for all }n\geq1.$$
Therefore
\begin{equation}\label{in}
(I-Q)\xi\in Y\mbox{ for all }\xi\in\K.
\end{equation}

We next construct a non-zero function in $L^\infty(X\times\T)$ which
annihilates $Y$. Put
$$I_\delta:=\{w\in\T:\abs{w-1}\leq\delta\},\quad k_\delta:=\frac{1}{m(I_\delta)}\chi_{I_\delta}\quad\mbox{and}\quad J_\delta:=J_{k_\delta},$$
and put $\eta_n:=J_\delta(P_n(1\otimes1))$ and
$\eta:=J_\delta(P(1\otimes1))$. Since $P_n\to P$ in the strong operator
topology, we have that $\eta_n\to\eta$ in $\K$, and from Lemma \ref{bdd}
we have that $\norm{\eta}_\infty\leq\norm{k_\delta}_2$ and
$\norm{\eta_n}_\infty\leq\norm{k_\delta}_2$ for all $n$. Note that
$\langle J_\delta\xi,1\otimes1\rangle=\langle\xi,1\otimes1\rangle$ for
all $\xi\in\K$, hence $\langle\eta,1\otimes1\rangle=\tau(P)>0$ and
$\eta\neq0$.

Fix $n\geq1$. From (\ref{rot}) we have that
$S^*R_w=R_w(S^*+(w-1)T^*)$ for all $w\in\T$, and since $T^*$ commutes
with $S^*$ it follows that
$$(S^*)^nR_w=\sum_{j=0}^n\binom{n}{j}(w-1)^jR_w(T^*)^j(S^*)^{n-j}.$$
Put $k_j(w):=k_\delta(w)(w-1)^j$ and $a_j:=(T^*)^j(S^*)^{n-j}P_n$ for
$0\leq j\leq n$. Since $J_\delta=\int_\T k_\delta(w)R_w\,dm(w)$, we
obtain that
$$(S^*)^n\eta_n=\sum_{j=0}^n\binom{n}{j}J_{k_j}(a_j(1\otimes1)).$$
We have that $\norm{k_j}_2\leq\delta^j\norm{k_\delta}_2$, and since
$\norm{T}\norm{S^{-1}}\leq1$, from (\ref{cut}) we have that
$\norm{a_j}\leq\norm{(S^*)^nP_n}\leq r_0^n$. From Lemma \ref{bdd} it
follows that
\begin{equation}\label{up}
\norm{(S^*)^n\eta_n}_\infty\leq\norm{k_\delta}_2r_0^n\sum_{j=0}^n\binom{n}{j}\delta^j=\norm{k_\delta}_2\bigl(r_0(1+\delta)\bigr)^n.
\end{equation}

Let $u\in Y$. Then there exists a sequence $(u_n)$ in $\K_p$ such that
$u_n\to u$ and $\limsup_n\norm{S_p^{-n}u_n}_p^{1/n}\leq\lambda^{-1}$.
Since $u_n=S_p^nS_p^{-n}u_n$, from (\ref{dual}) and (\ref{up}) we have
that
$$\abs{\langle u_n,\eta_n\rangle}=\abs{\langle S_p^{-n}u_n,(S^*)^n\eta_n\rangle}\leq\norm{k_\delta}_2\norm{S_p^{-n}u_n}_p\bigl(r_0(1+\delta)\bigr)^n,$$
and since $r_0(1+\delta)<\lambda$ it follows that
$\langle u_n,\eta_n\rangle\to0$. On the other hand, we have that
$\langle u_n,\eta_n\rangle\to\langle u,\eta\rangle$. Indeed, for
$N\geq1$ put $u^{(N)}:=u\chi_{\{\abs{u}\leq N\}}$. Then
$$\abs{\langle u_n,\eta_n\rangle-\langle u,\eta\rangle}\leq\norm{k_\delta}_2\norm{u_n-u}_p+2\norm{k_\delta}_2\norm{u-u^{(N)}}_1+\norm{u^{(N)}}_2\norm{\eta_n-\eta}_2,$$
and the claim follows by letting $n\to\infty$ and then $N\to\infty$.
Therefore
\begin{equation}\label{out}
\langle u,\eta\rangle=0\mbox{ for all }u\in Y.
\end{equation}

Assume towards a contradiction that $Y=L^p(X\times E)$ for some
measurable set $E\subseteq\T$. Since $\eta\neq0$, from (\ref{out}) we
have that $Y\neq\K_p$, hence the set $F:=\T\setminus E$ has positive
measure. From (\ref{in}) it follows that
$(I\otimes M_{\chi_F})(I-Q)=0$. From Proposition \ref{fact} we have that
$I\otimes M_{\chi_F}$ is a non-zero projection in $\M'$ and that $\M$ is
a factor. The set of all $c\in\M$ such that
$(I\otimes M_{\chi_F})c=0$ is a weakly closed two-sided ideal of $\M$
which does not contain $I$, hence it is $\{0\}$, and this contradicts
the fact that $Q\neq I$. Therefore $Y\neq L^p(X\times E)$ for every
measurable set $E\subseteq\T$.

For $A\in\{W_p\}'$ and $g\in L^\infty(\T)$ the operator $A\otimes M_g$
commutes with $T_p=W_p\otimes M_\zeta$, hence with $S_p^{-1}$, and it
follows that $(A\otimes M_g)Y\subseteq Y$. Since $Y$ is closed, from
Lemma \ref{vec} applied to the algebra $\{W_p\}'$ it follows that there
exists a non-trivial closed subspace of $L^p(X,\mu)$ which is invariant
under every operator in $\{W_p\}'$, and this finishes the proof for
$1\leq p\leq2$.

Assume now that $2<p<\infty$, hence $1<p'<2$. For
$A\in\B(L^p(X,\mu))$ we denote by $A^*$ the adjoint of $A$ on
$L^{p'}(X,\mu)$, that is,
$\langle Af,g\rangle=\langle f,A^*g\rangle$ for all $f\in L^p(X,\mu)$
and all $g\in L^{p'}(X,\mu)$. Since $\sigma$ is measure preserving, we
have that
$$W_p^*g=\psi\cdot(g\circ\sigma^{-1})\mbox{ for all }g\in L^{p'}(X,\mu),\mbox{ where }\psi:=\overline{\varphi}\circ\sigma^{-1}.$$
Note that $\sigma^{-1}$ is an ergodic invertible measure preserving
transformation and that
$\int_X\log\abs{\psi}\,d\mu=\int_X\log\abs{\varphi}\,d\mu>-\infty$. From
the first part of the proof, applied to $\sigma^{-1}$, $\psi$ and $p'$,
it follows that there exists a non-trivial closed subspace
$Z\subseteq L^{p'}(X,\mu)$ which is hyperinvariant for $W_p^*$. Since
$L^p(X,\mu)$ is the dual of $L^{p'}(X,\mu)$, the annihilator $Z^\perp$
of $Z$ in $L^p(X,\mu)$ is a non-trivial closed subspace of
$L^p(X,\mu)$. For
every $A\in\{W_p\}'$ we have that $A^*\in\{W_p^*\}'$, hence
$A^*Z\subseteq Z$ and $AZ^\perp\subseteq Z^\perp$. Therefore $Z^\perp$
is hyperinvariant for $W_p$, and this concludes the proof.
\end{proof}

\section{Bishop operators and related examples}\label{bishopsec}

Throughout this section we fix $1\leq p<\infty$. As we mentioned in the
Introduction, the Bishop operators are the
operators $W_{\varphi,\sigma}$ on $L^p[0,1)$ with $\sigma(t)=\{t+\alpha\}$
and $\varphi(t)=t$, and Corollary \ref{bishop} follows from Theorem
\ref{main} since $\sigma$ is ergodic and $\int_0^1\log t\,dt=-1$. In
this section we give some further applications of Theorem \ref{main}. We
first consider the Bishop-type operators
$h\mapsto\varphi(t)h(\{t+\alpha\})$.

\begin{corollary}\label{bishoptype}
Let $\alpha\in(0,1)$ be irrational and let $\varphi\in L^\infty[0,1)$ be
such that
$$\int_0^1\log\abs{\varphi(t)}\,dt>-\infty.$$
Then the operator
$h\mapsto\varphi(t)h(\{t+\alpha\})$ on $L^p[0,1)$ has a non-trivial
closed hyperinvariant subspace. This holds for instance when
$\varphi(t)=t^s$ with $s>0$, and when $\varphi$ is the restriction to
$[0,1)$ of a function which is analytic in a neighborhood of $[0,1]$ and
is not identically zero.
\end{corollary}

\begin{proof}
The rotation $t\mapsto\{t+\alpha\}$ is ergodic, and the claim follows
from Theorem \ref{main}. Clearly $\int_0^1\log t^s\,dt=-s$. If $\varphi$
is analytic in a neighborhood of $[0,1]$ and not identically zero, then
$\varphi$ has finitely many zeros in $[0,1]$, each of finite order, hence
$\int_0^1\log\abs{\varphi(t)}\,dt>-\infty$.
\end{proof}

MacDonald \cite{Mac90} obtained hyperinvariant subspaces for these
operators when $\alpha$ is not a Liouville number and $\varphi$ satisfies
certain regularity conditions, for instance when $\varphi$ is analytic in
a neighborhood of $[0,1]$, and Flattot \cite{Fl08} extended this to some
Liouville numbers.

For $\beta\in(0,1)$ we put $(T_\beta h)(t)=t\,h(\{t+\beta\})$ on
$L^p[0,1)$, also when $\beta$ is rational.

\begin{corollary}\label{products}
Let $\alpha_1,\dots,\alpha_k\in(0,1)$ be such that
$\alpha_1+\dots+\alpha_k$ is irrational. Then the product
$T_{\alpha_1}T_{\alpha_2}\cdots T_{\alpha_k}$ has a non-trivial closed
hyperinvariant subspace on $L^p[0,1)$.
\end{corollary}

\begin{proof}
Put $s_0:=0$ and $s_j:=\alpha_1+\dots+\alpha_j$ for $1\leq j\leq k$. An
easy induction on $k$ shows that
$$(T_{\alpha_1}T_{\alpha_2}\cdots T_{\alpha_k}h)(t)=\psi(t)h(\{t+s_k\}),\mbox{ where }\psi(t):=\prod_{j=0}^{k-1}\{t+s_j\}.$$
Since $s_k$ is irrational, the rotation $t\mapsto\{t+s_k\}$ is ergodic.
Since $t\mapsto\{t+s\}$ preserves the Lebesgue measure on $[0,1)$ for
every $s\in\mathbb{R}$, we have that
$\int_0^1\log\{t+s_j\}\,dt=\int_0^1\log t\,dt=-1$ for all $j$, hence
$\int_0^1\log\psi(t)\,dt=-k$, and the claim follows from Theorem
\ref{main}.
\end{proof}

Chalendar and Partington \cite{CP08} obtained hyperinvariant subspaces
for finite products of Bishop operators when $\alpha_1+\dots+\alpha_k$
satisfies a Diophantine condition.

For $x\in[0,1)^d$ and $\alpha\in\mathbb{R}^d$ we put
$\{x+\alpha\}:=(\{x_1+\alpha_1\},\dots,\{x_d+\alpha_d\})$.

\begin{corollary}\label{tori}
Let $\alpha\in\mathbb{R}^d$ be such that the numbers
$1,\alpha_1,\dots,\alpha_d$ are linearly independent over $\Q$, and let
$\varphi\in L^\infty([0,1)^d)$ be such that
$$\int_{[0,1)^d}\log\abs{\varphi(x)}\,dx>-\infty.$$
Then the operator $h\mapsto\varphi(x)h(\{x+\alpha\})$ on
$L^p([0,1)^d)$ has a non-trivial closed hyperinvariant subspace. This
holds for instance when $\varphi(x)=x_1x_2\cdots x_d$ and when
$\varphi(x)=x_1+\dots+x_d$.
\end{corollary}

\begin{proof}
It is well known that the rotation $x\mapsto\{x+\alpha\}$ of $[0,1)^d$
is ergodic when $1,\alpha_1,\dots,\alpha_d$ are linearly independent
over $\Q$, and the claim follows from Theorem \ref{main}. Clearly
$\int_{[0,1)^d}\log(x_1x_2\cdots x_d)\,dx=-d$, and since
$x_1\leq x_1+\dots+x_d$ we have that
$\int_{[0,1)^d}\log(x_1+\dots+x_d)\,dx\geq-1$.
\end{proof}

MacDonald \cite{Mac91} obtained hyperinvariant subspaces for these
operators when $\alpha$ satisfies a Diophantine condition and $\varphi$
satisfies certain regularity conditions, and Androulakis and Flattot
\cite{AF11} obtained them for certain weights $\varphi$, under a condition on
the discrepancy of the transformation.

\section{Final remarks}\label{final}

Let $(X,\mu)$ be a standard probability space without atoms, let
$\sigma$ be an invertible measure preserving transformation of $X$, let
$\varphi\in L^\infty(X,\mu)$ be such that $\varphi$ is not identically
zero, and let $1\leq p<\infty$. We collect what is known
about the existence of non-trivial closed invariant and hyperinvariant
subspaces for $W_p$, the operator $h\mapsto\varphi\cdot(h\circ\sigma)$
on $L^p(X,\mu)$.
\begin{enumerate}
\item If $\sigma$ is not ergodic and $A\subseteq X$ is a measurable set
such that $\mu(\sigma^{-1}A\,\triangle\,A)=0$ and $0<\mu(A)<1$, then
$M_{\chi_A}$ commutes with $W_p$, hence $L^p(A,\mu)$ is a non-trivial
closed invariant subspace for $W_p$. We do not know if $W_p$ always has
a non-trivial closed hyperinvariant subspace in this case when $W_p$ is
not a scalar multiple of the identity.
\item If $\varphi=0$ on a set of positive measure, then the closure of
the range of $W_p$ is $L^p(\{\varphi\neq0\},\mu)$, and it is a
non-trivial closed hyperinvariant subspace for $W_p$. Indeed, the range
of $W_p$ is $\varphi\cdot L^p(X,\mu)$, and its closure is hyperinvariant
since $AW_ph=W_pAh$ for all $A\in\{W_p\}'$ and $h\in L^p(X,\mu)$.
\item If $\sigma$ is ergodic and $\int_X\log\abs{\varphi}\,d\mu>-\infty$,
then $W_p$ has a non-trivial closed hyperinvariant subspace by Theorem
\ref{main}.
\item The remaining case for invariant subspaces is when $\sigma$ is
ergodic, $\varphi\neq0$
almost everywhere and $\int_X\log\abs{\varphi}\,d\mu=-\infty$. In this
case the Brown measure of $T$ is the Dirac measure at $0$ (see the
paragraph before Lemma \ref{notdirac}), and Theorem \ref{hs} and Theorem
\ref{hs2} do not provide any information. For irrational rotations, the question whether in this
case $T$ has non-trivial invariant projections in $\M$ was asked by Zhu,
Fang and Shi \cite{ZFS17}. It is asserted in \cite{OAI26} that for every
irrational rotation there exists a continuous function
$\varphi\geq0$ on the circle with a single zero and
$\int\log\varphi=-\infty$ for which the only projections $P\in\M$ with
$TP=PTP$ are $0$ and $I$ (see Theorem 1.1 there). We have not verified
this assertion. If it is correct, then for such $\varphi$ Proposition
\ref{proj} does not provide invariant subspaces for $W$.
\end{enumerate}

We finish with the following question.

\begin{question}
Let $\sigma$ be an ergodic invertible measure preserving transformation
of a standard probability space $(X,\mu)$ without atoms, and let
$\varphi\in L^\infty(X,\mu)$ be such that $\varphi\neq0$ almost
everywhere and $\int_X\log\abs{\varphi}\,d\mu=-\infty$. Does
$W_{\varphi,\sigma}$ have a non-trivial closed invariant subspace on
$L^2(X,\mu)$?
\end{question}

\section*{Declaration of AI use}

While examining the preprint \cite{OAI26} and the paper \cite{ZFS17}, the
author used \mbox{GPT-6}~Astra (OpenAI). The model noted that the
operators studied in \cite{ZFS17} include the operators
$T_\alpha\otimes M_\zeta$, where $T_\alpha$ is a Bishop operator, and it
suggested that the theorem of Haagerup and Schultz could be used to
obtain invariant subspaces for the Bishop operators. Starting from this
suggestion, the author developed the approach of the paper with the
assistance of \mbox{GPT-6}~Astra, including the setup for general ergodic
weighted translation operators and the extension of the proof to
$L^p(X,\mu)$ for $p\neq2$. \mbox{GPT-6}~Astra and Claude Opus 5.5
(Anthropic) were also used to search the literature, to check the
references, and to help draft and revise the paper. The author has
checked all the statements, all the proofs and all the references, and
takes full responsibility for the content of the paper.

\end{document}